\documentclass[11pt,a4paper]{article}

\usepackage[T1]{fontenc}
\usepackage{lmodern,amsmath,amssymb,amsthm,authblk}

\usepackage[margin=28mm]{geometry}
\usepackage[hidelinks]{hyperref}
\newtheorem{theorem}{Theorem}[section]
\newtheorem{lemma}[theorem]{Lemma}
\theoremstyle{definition}
\newtheorem{definition}[theorem]{Definition}
\newcommand{\R}{\mathbb R}

\newcommand{\calC}{\mathcal C}
\newcommand{\calU}{\mathcal U}
\newcommand{\LCP}{\operatorname{LCP}}
\newcommand{\nset}{\underline{n}}
\DeclareMathOperator{\Pos}{pos}
\DeclareMathOperator{\rank}{rank}
\DeclareMathOperator{\sgn}{sgn}
\DeclareMathOperator{\Span}{span}
\DeclareMathOperator{\intr}{int}
\DeclareMathOperator{\ri}{ri}
\title{A proof of Stone's conjecture on fully semimonotone matrices}
\author{Seyed Mohsen Miri\thanks{\texttt{mohsenmiri@um.ac.ir} (Corresponding author)}}
\author{Sohrab Effati\thanks{\texttt{s-effati@um.ac.ir}}}
\affil{Department of Applied Mathematics, Faculty of Mathematical Sciences, Ferdowsi University of Mashhad, P.O. Box 1159, Mashhad 91775, Iran}

\date{}

\begin{document}
\maketitle


\vspace{-8mm}
\begin{abstract}
In 1981, Richard E. Stone conjectured that every fully semimonotone $Q_0$-matrix is a $P_0$-matrix.
Although this conjecture has been established for matrices of small order and for several special subclasses, its general form has remained open.
In this paper, we prove the conjecture for matrices of arbitrary order.
The proof is based on a new geometric property of strongly degenerate complementary cones of fully semimonotone $Q_0$-matrices.
\end{abstract}
\noindent\textbf{Keywords:} linear complementarity problem, Stone's conjecture, $P_0$-matrices, $Q_0$-matrices, fully semimonotone matrices.

\section{Introduction}\label{sec:intro}
The study of matrix classes and their relationships is a fundamental part of the theory of the linear complementarity problem (LCP).
Among these classes, $P_0$-matrices, semimonotone matrices, and $Q_0$-matrices are of particular interest.
We refer the reader to \cite{CottlePangStone2009} for a comprehensive treatment of the LCP and its associated matrix classes.

In his doctoral dissertation in 1981, Stone \cite{Stone1981} proved that $U\cap Q_0\subseteq P_0$, where $U$ denotes
the class of matrices for which the associated LCP has a unique solution for every right-hand side in the interior of the complementary
range.
He conjectured that the same inclusion holds when $U$ is replaced by the larger class $E_0^f$ of fully semimonotone matrices.
In other words, Stone’s conjecture asserts that
\[
    E_0^f\cap Q_0\subseteq P_0.
\]

In 1995, Murthy and Parthasarathy \cite{MurthyParthasarathy1995} proved the conjecture for matrices of order at most four and obtained results for higher orders under additional hypotheses.
Subsequently, Biswas and Murthy \cite{BiswasMurthy1997} announced in 1997 a proof of the conjecture for matrices of order five.
Murthy and Parthasarathy \cite{MurthyParthasarathy1998} extended the range of known cases in 1998 by establishing the inclusion $C_0^f\cap Q_0\subseteq P_0$, where $C_0^f$ denotes the class of fully copositive matrices, a subclass of $E_0^f$.

Further related results were obtained in 2001 by Mohan, Neogy, and Das \cite{MohanNeogyDas2001}, who showed that $E_0^f\cap D^c\subseteq P_0$, where $D^c$ denotes the Doverspike class of matrices.

In 2013, Murthy, Parthasarathy, and Sridhar \cite{MurthyParthasarathySridhar2013} established Stone's conjecture under the additional assumption that the complementary cones have no partial incidence.
Despite these advances, Stone's conjecture has remained open.

In this paper, we provide a proof of Stone's conjecture in its full generality.
The key step in the proof is to establish a geometric property of strongly degenerate complementary cones of fully semimonotone $Q_0$-matrices.
More precisely, we show that if $M$ is an $n\times n$ matrix in $E_0^f\cap Q_0$, then every strongly degenerate complementary cone of $M$ of dimension $n-1$ is contained in the boundary of its complementary range $K(M)$.

Combining this result with the degree-theoretic properties of the LCP, we show that every nonzero principal minor of $M$ is positive, thereby establishing the conjecture.

The rest of this paper is organized as follows.
In section~\ref{sec:prelim}, we introduce the notation and recall some definitions and known results needed throughout the paper.
In section~\ref{sec:boundary}, we establish a boundary property of strongly degenerate complementary cones of \(E_0^f\cap Q_0\)-matrices.
In section~\ref{sec:proof}, we use this property to prove Stone's conjecture.
Section~\ref{sec:conclusion} contains concluding remarks.

\section{Preliminaries}\label{sec:prelim}
Throughout the paper, $\nset=\{1,\ldots,n\}$, and all matrices and vectors are real. For $\alpha,\beta\subseteq\nset$, $M_{\alpha\beta}$ denotes the submatrix of $M$ with row indices in $\alpha$ and column indices in $\beta$.
We write $\bar\alpha=\nset\setminus\alpha$, $M_{\alpha\cdot}$ for the rows indexed by $\alpha$, and $M_{\cdot j}$ for the $j$th column.
Vector and matrix inequalities are componentwise.
The symbol $e_i$ denotes the $i$th standard unit vector of the appropriate dimension, and $I$ denotes the identity matrix of the appropriate order.

Given $M\in\R^{n\times n}$ and $q\in\R^n$, the linear complementarity problem $\LCP(M,q)$ consists in finding $z\in\R^n$ satisfying
\begin{equation}\label{eq:lcp}
 z\geq0,\qquad w=Mz+q\geq0,\qquad z^Tw=0.
\end{equation}
We denote the feasible set and the solution set by
\begin{align*}
 F(M,q)&=\{z\in\R^n:z\geq0,\ Mz+q\geq0\},\\
 S(M,q)&=\{z\in F(M,q):z^T(Mz+q)=0\},
\end{align*}
respectively. The complementary range of $M$ is
\[
 K(M)=\{q\in\R^n:S(M,q)\ne\varnothing\}.
\]

For a matrix $B$ with $m$ columns, write $\Pos B=\{Bx:x\in\R^m,\ x\geq0\}$ for its finitely generated cone. For $\alpha\subseteq\nset$, the complementary matrix $C_M(\alpha)$ is defined columnwise by
\[
 (C_M(\alpha))_{\cdot j}=\begin{cases}
 -M_{\cdot j},&j\in\alpha,\\
 e_j,&j\notin\alpha.
 \end{cases}
\]

The cone $\Pos C_M(\alpha)$ is called a complementary cone of $M$. The complementarity conditions in \eqref{eq:lcp} imply that
\begin{equation}\label{eq:range}
 K(M)=\bigcup_{\alpha\subseteq\nset}\Pos C_M(\alpha).
\end{equation}

In particular, $K(M)$ is closed and contains $\R^n_{+}$, so it has nonempty interior. The dimension of a cone is the dimension of its linear span. After placing the indices of $\alpha$ first by a simultaneous permutation of rows and columns, one has
\begin{equation}\label{eq:blockC}
 C_M(\alpha)=
 \begin{bmatrix}-M_{\alpha\alpha}&0\\-M_{\bar\alpha\alpha}&I\end{bmatrix}.
\end{equation}
Consequently,
\begin{equation}\label{eq:rankC}
 \dim\Pos C_M(\alpha)=\rank C_M(\alpha)
 =\rank M_{\alpha\alpha}+n-|\alpha|.
\end{equation}

A complementary cone of $M$ is called full-dimensional (or full) when its dimension is $n$. Otherwise, it is degenerate. It is called strongly degenerate if there exists $d\in\R^n$ such that $d\geq0$, $d\ne0$, and $C_M(\alpha)d=0$.

For $\alpha\subseteq\nset$ with $\det M_{\alpha\alpha}\ne0$, denote by $M^\alpha$ the principal pivot transform (PPT) of $M$ with respect to $\alpha$.
With the indices in $\alpha$ placed first, this matrix takes the form
\[
 M^\alpha=\begin{bmatrix}
 M_{\alpha\alpha}^{-1} & -M_{\alpha\alpha}^{-1}M_{\alpha\bar\alpha}\\
 M_{\bar\alpha\alpha}M_{\alpha\alpha}^{-1} & M/M_{\alpha\alpha}
 \end{bmatrix},
\]
where $M/M_{\alpha\alpha}$ denotes the Schur complement of $M_{\alpha\alpha}$ in $M$, that is,
\[
M/M_{\alpha\alpha}=M_{\bar\alpha\bar\alpha}-M_{\bar\alpha\alpha}M_{\alpha\alpha}^{-1}M_{\alpha\bar\alpha}.
\]
By convention, $\det M_{\varnothing\varnothing}=1$ and $M^\varnothing=M$.

We recall the following matrix classes (see \cite{CottlePangStone2009}):
\begin{itemize}
 \item $P_0$: matrices all of whose principal minors are nonnegative;
 \item $E_0$: semimonotone matrices, i.e., for every nonzero $z\in\R_+^n$ there is an index $i$ such that $z_i>0$ and $(Mz)_i\geq0$;
 \item $Q_0$: matrices for which $F(M,q)\ne\varnothing$ implies $S(M,q)\ne\varnothing$ for every $q\in\R^n$;
 \item $E_0^f$: fully semimonotone matrices, i.e., matrices all of whose principal pivot transforms are semimonotone.
\end{itemize}

It is well known that $P_0\subseteq E_0^f$.
Every principal submatrix of an $E_0$-matrix is an $E_0$-matrix.
Moreover, if $M\in E_0$ and $q>0$, then $S(M,q)=\{0\}$.
Also, from the definition of $Q_0$ we have
\begin{equation}\label{eq:Q0}
 M\in Q_0\quad\Longleftrightarrow\quad K(M)=\Pos[-M,\ I].
\end{equation}
Thus $K(M)$ is convex whenever $M\in Q_0$.

Both $E_0^f$ and $Q_0$ are invariant under principal pivot transforms.

We shall use the standard identities, with $A=M^\alpha$,
\begin{align}
 C_A(\beta)&=C_M(\alpha)^{-1}C_M(\alpha\mathbin{\triangle}\beta),\label{eq:pptcone}\\
 K(A)&=C_M(\alpha)^{-1}K(M),\label{eq:pptrange}\\
 \det A_{\beta\beta}&=\frac{\det M_{\alpha\mathbin{\triangle}\beta,\alpha\mathbin{\triangle}\beta}}{\det M_{\alpha\alpha}},\label{eq:pptminor}
\end{align}
where $\triangle$ denotes symmetric difference.
These properties follow from principal pivoting; see \cite{CottlePangStone2009}.

For a set $X\subseteq\mathbb{R}^n$, we denote its interior, relative interior, and boundary by $\operatorname{int}X$, $\operatorname{ri}X$, and $\partial X$, respectively.

We conclude this section by recalling the following lemma, which motivates the first result of the next section.
\begin{lemma}[{\cite[Theorem 2.9]{MurthyParthasarathy1995}}]\label{lem:column}
Let $M\in\R^{n\times n}\cap E_0\cap Q_0$.
Suppose that for some $k,l\in\nset$, $M_{kk}=0$ and $M_{kl}>0$.
Then there exists $i\in\nset$ such that $M_{ik}<0$.
\end{lemma}

\section{Strongly degenerate complementary cones}\label{sec:boundary}
In this section, we establish a geometric property of strongly degenerate complementary cones that plays a central role in our proof of Stone's conjecture. 

\begin{lemma}\label{lem:rows}
Let $M\in\R^{n\times n}\cap E_0\cap Q_0$ and suppose that $M_{\cdot1}\geq0$. For $k\in\nset$, set $\alpha=\{1,\ldots,k\}$. If $M_{\alpha\alpha}$ is strictly upper triangular and $\rank M_{\alpha\alpha}=k-1$, then $M_{\alpha\cdot}\leq0$.
\end{lemma}

\begin{proof}
We proceed by induction on $k$.
For $k=1$, the rank assumption implies that $M_{11}=0$.
Suppose by contradiction that there exists $l\in\nset$ such that $M_{1l}>0$.
By Lemma~\ref{lem:column}, there exists $i\in\nset$ with $M_{i1}<0$, contradicting the assumption $M_{\cdot1}\geq0$.
Thus the assertion holds for $k=1$.

Suppose that the assertion holds for every positive integer less than $k$, where $k\geq2$. Let $\alpha=\{1,\ldots,k\}$ and suppose that $M_{\alpha\alpha}$ is strictly upper triangular with rank $k-1$. Strict upper triangularity implies
\begin{equation}\label{eq:triangular}
 M_{ij}=0,\qquad i=1,\ldots,k,\quad j=1,\ldots,i.
\end{equation}
In particular, the first column and the last row of $M_{\alpha\alpha}$ are zero. Since $\rank M_{\alpha\alpha}=k-1$, the upper triangular submatrix obtained by deleting the first column and the last row is nonsingular. Hence
\begin{equation}\label{eq:superdiag}
 M_{i,i+1}\ne0,\qquad i=1,\ldots,k-1.
\end{equation}
For $\beta=\{1,\ldots,k-1\}$, it follows from \eqref{eq:superdiag} and strict upper triangularity that $\rank M_{\beta\beta}=k-2$. Therefore, by the induction hypothesis,
\begin{equation}\label{eq:previousrows}
 M_{ij}\leq0,\qquad i=1,\ldots,k-1,\quad j=1,\ldots,n.
\end{equation}
In view of \eqref{eq:triangular} and \eqref{eq:previousrows}, it remains to show that $M_{kj}\leq0$ for every $j\in\bar\alpha$. Suppose, to the contrary, that there is an index $l\in\bar\alpha$ such that $M_{kl}>0$.

Combining \eqref{eq:superdiag} and \eqref{eq:previousrows} yields
\begin{equation}\label{eq:strictsuperdiag}
 M_{i,i+1}<0,\qquad i=1,\ldots,k-1.
\end{equation}
Choose positive scalars $\eta$ and $\rho$ such that
\begin{align}
 \eta&>-M_{il}, &&i=1,\ldots,n,\label{eq:eta}\\
 \rho&>\eta\sum_{j=1}^{k-1}\frac{|M_{i,j+1}|}{-M_{j,j+1}},&&i=k+1,\ldots,n.\label{eq:rho}
\end{align}
Such a choice is possible by \eqref{eq:strictsuperdiag}. Define $q\in\R^n$ by
\[
 q_i=\begin{cases}
 \eta,&i\in\{1, \ldots, k-1\},\\
 -M_{kl},&i=k,\\
 \eta+\rho,&i\in\{k+1, \ldots, n\}.
 \end{cases}
\]
For every $i\in\nset$, we have
\[
 (Me_l+q)_i=\begin{cases}
 M_{il}+\eta,&i\in\{1, \ldots, k-1\},\\
 0,&i=k,\\
 M_{il}+\eta+\rho,&i\in\{k+1, \ldots, n\}.
 \end{cases}
\]
By \eqref{eq:eta}, $Me_l+q\geq0$, so $e_l\in F(M,q)$. As $M\in Q_0$, we have $S(M,q)\ne\varnothing$.
Take $z\in S(M,q)$ and set $w=Mz+q$.

From \eqref{eq:triangular} and \eqref{eq:previousrows}, for each $i=1,\ldots,k-1$,
\[
 0\leq w_i=\sum_{j=i+1}^n M_{ij}z_j+q_i
 \leq M_{i,i+1}z_{i+1}+q_i.
\]
Using \eqref{eq:strictsuperdiag}, we obtain
\begin{equation}\label{eq:zbound}
 0\leq z_{i+1}\leq\frac{q_i}{-M_{i,i+1}}
 =\frac{\eta}{-M_{i,i+1}},\qquad i=1,\ldots,k-1.
\end{equation}

For $i=k+1,\ldots,n$, the definition of $q$ and the assumption $M_{\cdot1}\geq0$ give
\begin{align*}
 q_i+\sum_{j=1}^k M_{ij}z_j
 &=\eta+\rho+M_{i1}z_1+\sum_{j=1}^{k-1}M_{i,j+1}z_{j+1}\\
 &>\rho+\sum_{j=1}^{k-1}M_{i,j+1}z_{j+1}\\
 &\geq\rho-\sum_{j=1}^{k-1}|M_{i,j+1}|z_{j+1}.
\end{align*}
Combining this inequality with \eqref{eq:zbound} and \eqref{eq:rho}, we obtain
\[
 q_i+\sum_{j=1}^k M_{ij}z_j
 >\rho-\eta\sum_{j=1}^{k-1}\frac{|M_{i,j+1}|}{-M_{j,j+1}}>0,
 \qquad i\in\bar\alpha.
\]
Thus
\begin{equation}\label{eq:positiveq}
 q_{\bar\alpha}+M_{\bar\alpha\alpha}z_\alpha>0.
\end{equation}
Since $0\leq z_{\bar\alpha}\perp w_{\bar\alpha}\geq0$ and
\[
 w_{\bar\alpha}=M_{\bar\alpha\bar\alpha}z_{\bar\alpha}
 +\bigl(q_{\bar\alpha}+M_{\bar\alpha\alpha}z_\alpha\bigr),
\]
we have
\[
 z_{\bar\alpha}\in S\bigl(M_{\bar\alpha\bar\alpha},
 q_{\bar\alpha}+M_{\bar\alpha\alpha}z_\alpha\bigr).
\]
Because $M_{\bar\alpha\bar\alpha}\in E_0$, \eqref{eq:positiveq} implies $z_{\bar\alpha}=0$. On the other hand, \eqref{eq:triangular} gives $M_{k\alpha}=0$. It follows that
\begin{align*}
 w_k &= (Mz+q)_k \\
     &= M_{k\alpha}z_\alpha+M_{k\bar\alpha}z_{\bar\alpha}+q_k \\
     &= q_k \\
     &= -M_{kl} \\
     &<0,
\end{align*}
contradicting $w\geq0$. This completes the induction.
\end{proof}

\begin{lemma}\label{lem:boundarytri}
Let $M\in\R^{n\times n}\cap E_0\cap Q_0$. For $k\in\nset$, set $\alpha=\{1,\ldots,k\}$. If $M_{\alpha\alpha}$ is strictly upper triangular and $\Pos C_M(\alpha)$ is a strongly degenerate complementary cone of dimension $n-1$, then
\[
 \Pos C_M(\alpha)\subseteq\partial K(M).
\]
\end{lemma}

\begin{proof}
By \eqref{eq:rankC} and the dimension assumption,
\begin{equation}\label{eq:rankk}
 \rank M_{\alpha\alpha}=k-1.
\end{equation}
Since $M_{\alpha\alpha}$ is strictly upper triangular, its first column is zero. Consequently, \eqref{eq:rankk} gives
\begin{equation}\label{eq:kernel}
 \ker M_{\alpha\alpha}=\Span\{e_1\},
\end{equation}
where $e_1$ is the first standard unit vector of $\R^k$.

Strong degeneracy of $\Pos C_M(\alpha)$ implies that there exists a nonzero vector $d\geq0$ such that $C_M(\alpha)d=0$. Using \eqref{eq:blockC}, we have
\begin{align}
 M_{\alpha\alpha}d_\alpha&=0,\label{eq:d1}\\
 -M_{\bar\alpha\alpha}d_\alpha+d_{\bar\alpha}&=0.\label{eq:d2}
\end{align}
By \eqref{eq:kernel} and \eqref{eq:d1}, $d_\alpha=\lambda e_1$ for some $\lambda\geq0$. In fact, $\lambda>0$, since otherwise \eqref{eq:d2} would imply $d_{\bar\alpha}=0$, contrary to $d\ne0$. Hence \eqref{eq:d2} yields
\[
 0\leq d_{\bar\alpha}=M_{\bar\alpha\alpha}d_\alpha
 =\lambda M_{\bar\alpha 1}.
\]
It follows that $M_{\bar\alpha 1}\geq0$. Since $M_{\alpha1}=0$ by strict upper triangularity, we obtain $M_{\cdot1}\geq0$. Lemma~\ref{lem:rows} now implies $M_{\alpha\cdot}\leq0$, and, in particular,
\begin{equation}\label{eq:lastrow}
 M_{k\cdot}\leq0.
\end{equation}
Since $M\in Q_0$, we have $K(M)=\Pos[-M,\ I]$.
It follows from \eqref{eq:lastrow} that $q_k\geq0$ for every $q\in K(M)$.
Thus
\begin{equation}\label{eq:halfspace}
 K(M)\subseteq\{q\in\R^n:q_k\geq0\}.
\end{equation}
On the other hand, since $M_{\alpha\alpha}$ is strictly upper triangular, $M_{k\alpha}=0$. It follows that the $k$th row of $C_M(\alpha)$ is zero, and hence
\begin{equation}\label{eq:hyperplane}
 \Pos C_M(\alpha)\subseteq\{q\in\R^n:q_k=0\}.
\end{equation}
Since $\intr K(M)\subseteq\{q:q_k>0\}$ by \eqref{eq:halfspace}, \eqref{eq:hyperplane} implies that
\begin{equation}\label{eq:notint}
  \Pos C_M(\alpha)\cap\intr K(M)=\varnothing.
\end{equation}
As $\Pos C_M(\alpha)\subseteq K(M)$, it follows from \eqref{eq:notint} that $\Pos C_M(\alpha)\subseteq\partial K(M)$.
\end{proof}

\begin{theorem}\label{thm:boundary}
Let $M\in\R^{n\times n}\cap E_0^f\cap Q_0$ and let $\alpha\subseteq\nset$.
If $\Pos C_M(\alpha)$ is a strongly degenerate complementary cone of dimension $n-1$, then
\[
 \Pos C_M(\alpha)\subseteq\partial K(M).
\]
\end{theorem}

\begin{proof}
Since $\Pos C_M(\alpha)$ is degenerate, $\det M_{\alpha\alpha}=0$.
Choose an inclusion-maximal subset $\theta\subset\alpha$ such that $\det M_{\theta\theta}\ne0$.
Such a subset exists because $\det M_{\varnothing\varnothing}\neq0$.
Set $A=M^\theta$.
By the invariance of $E_0^f$ and $Q_0$ under PPTs, we have $A\in E_0^f\cap Q_0$.
Let $\beta=\alpha\setminus\theta$ and note that $\beta\ne\varnothing$.

Since $\theta\triangle\beta=\alpha$, \eqref{eq:pptcone} gives
\begin{equation}\label{eq:transcone}
 C_A(\beta)=C_M(\theta)^{-1}C_M(\alpha).
\end{equation}
As $C_M(\theta)$ is nonsingular, we have
\[
 \dim\Pos C_A(\beta)=\rank C_A(\beta)
 =\rank C_M(\alpha)=\dim\Pos C_M(\alpha)=n-1.
\]
For every nonempty $\eta\subseteq\beta$, the maximality of $\theta$ implies that $\det M_{\theta\cup\eta,\theta\cup\eta}=0$.
Since $\theta\cap\eta=\varnothing$, we have $\theta\cup\eta=\theta\triangle\eta$.
Using \eqref{eq:pptminor}, we therefore obtain
\[
 \det A_{\eta\eta}=\frac{\det M_{\theta\cup\eta,\theta\cup\eta}}{\det M_{\theta\theta}}=0,  \qquad \varnothing\neq\eta\subseteq\beta.
\]
Furthermore, by the strong degeneracy of $\Pos C_M(\alpha)$ there exists a nonzero vector $d\geq0$ such that $C_M(\alpha)d=0$. Equation \eqref{eq:transcone} yields $C_A(\beta)d=0$, showing that $\Pos C_A(\beta)$ is also strongly degenerate.

Since all nonempty principal minors of $A_{\beta\beta}$ vanish, there is a simultaneous permutation of its rows and columns that makes it strictly upper triangular (see \cite[Corollary 6.3.9]{vandenEssen2000}). Extend this permutation to the indices of $A$ so that the indices corresponding to $\beta$ are placed first. Simultaneous permutations preserve membership in $E_0$ and $Q_0$, as well as the dimension and strong degeneracy of the corresponding complementary cones. Applying Lemma~\ref{lem:boundarytri} to the permuted matrix and undoing the permutation gives
\begin{equation}\label{eq:boundaryA}
 \Pos C_A(\beta)\subseteq\partial K(A).
\end{equation}
Define $T:\R^n\to\R^n$ by $T(q)=C_M(\theta)q$. From \eqref{eq:transcone} and the PPT properties recalled in section~\ref{sec:prelim},
\[
 T(\Pos C_A(\beta))=\Pos C_M(\alpha),\qquad T(K(A))=K(M).
\]
Because $T$ is a nonsingular linear map, it is a homeomorphism of $\R^n$, and therefore
\[
 T(\partial K(A))=\partial T(K(A))=\partial K(M).
\]
Applying $T$ to \eqref{eq:boundaryA} gives
\[
T(\Pos C_A(\beta))\subseteq T(\partial K(A)),
\]
and thus
\[
 \Pos C_M(\alpha)\subseteq \partial K(M).
\]
\end{proof}

\section{Main result}\label{sec:proof}
In this section, we prove Stone's conjecture by applying Theorem~\ref{thm:boundary}.
We first recall some notation and results from the geometric and degree-theoretic treatment of the LCP in \cite{CottlePangStone2009}.

\begin{definition}\label{def:CU}
Let $M\in\R^{n\times n}$. Denote by $\calC(M)$ the union of all strongly degenerate complementary cones of $M$, and by $\calU(M)$ the union of all facets of the complementary cones of $M$.
\end{definition}

For $q\notin\calU(M)$ for which the degree is defined, write $\deg_M(q)$ for the LCP degree, associated with the piecewise linear map $x\mapsto x^+-Mx^-$, where $x_i^+=\max\{x_i,0\}$ and $x_i^-=\max\{-x_i,0\}$.

\begin{lemma}[{\cite[Proposition 2.9.15]{CottlePangStone2009}}] \label{lem:path}
Let $X$ and $Y$ be subsets of $\R^n$.
Suppose that $X$ is path connected, $X=\ri X$, and $Y$ is closed.
If $\dim X-\dim Y \geq 2$, then $X \setminus Y$ is path connected.
\end{lemma}

Note that, by successive applications of Lemma~\ref{lem:path}, its conclusion remains valid when $Y$ is a finite union of closed sets $Y_i$, each satisfying $\dim X-\dim Y_i\geq 2$.

\begin{lemma}[{\cite[Theorem 6.1.17]{CottlePangStone2009}}]\label{lem:degree}
Let $M\in\R^{n\times n}$. If $p,q\in\R^n\setminus\calU(M)$ belong to the same connected component of $\R^n\setminus\calC(M)$, then
\[
 \deg_M(q)=\deg_M(p).
\]
\end{lemma}

\begin{lemma}[{\cite[Theorem 6.6.6]{CottlePangStone2009}}]\label{lem:full}
Let $M\in\R^{n\times n}$. Then $M\in E_0^f$ if and only if, for every full complementary cone $\Pos C_M(\alpha)$, no other complementary cone intersects $\intr \Pos C_M(\alpha)$.
In this case, for every $q\in\intr\Pos C_M(\alpha)$,
\begin{equation}\label{eq:degreevalue}
 \deg_M(q)=\sgn(\det M_{\alpha\alpha}).
\end{equation}
\end{lemma}

We are now in a position to prove the main result of the paper.

\begin{theorem}[Stone's conjecture]\label{thm:stone}
$E_0^f\cap Q_0\subseteq P_0$.
\end{theorem}

\begin{proof}
Let $M\in\R^{n\times n}\cap E_0^f\cap Q_0$.
For $n=1$, the assertion follows immediately from semimonotonicity, which implies $M_{11}\geq0$. Hence assume that $n\geq2$.

Set $X=\intr K(M)$ and let $Y$ be the union of all strongly degenerate complementary cones of $M$ whose dimensions are at most $n-2$.
Since $M\in Q_0$, $K(M)$ is convex, and since $\R^n_+\subseteq K(M)$, $X$ is nonempty, open, and convex.
Hence, $\dim X=n$.


The set $Y$ is the union of finitely many closed cones, each of dimension at most $\dim X-2$.
Hence, by the observation following Lemma~\ref{lem:path}, $X\setminus Y$ is path connected.

By Theorem~\ref{thm:boundary}, all strongly degenerate complementary cones of dimension $n-1$ are contained in $\partial K(M)$ and hence are disjoint from $X$. As every strongly degenerate complementary cone has dimension at most $n-1$, we obtain $X\cap\calC(M)=X\cap Y$.
Therefore,
\[
 X\setminus\calC(M)=X\setminus Y.
\]
Consequently, $X\setminus\calC(M)$ is path connected.

Let $\alpha\subseteq\nset$ be such that $\det M_{\alpha\alpha}\ne0$. Then $\Pos C_M(\alpha)$ is a full complementary cone, and
\begin{equation}\label{eq:fullinX}
 \intr\Pos C_M(\alpha)\subseteq X.
\end{equation}
Since $M\in E_0^f$, Lemma~\ref{lem:full} implies that no other complementary cone meets $\intr\Pos C_M(\alpha)$. In particular,
\begin{align}
 \calC(M)\cap\intr\Pos C_M(\alpha)&=\varnothing,\label{eq:noc}\\
 \calU(M)\cap\intr\Pos C_M(\alpha)&=\varnothing.\label{eq:nou}
\end{align}

Choose $p\in\R^n$ with $p>0$ and $q\in\intr\Pos C_M(\alpha)$.
By \eqref{eq:fullinX}--\eqref{eq:nou}, $q\in X\setminus\calC(M)$ and $q\notin\calU(M)$.
Since $\Pos C_M(\varnothing)$ is a full complementary cone and $p\in\intr\Pos C_M(\varnothing)$, the same argument yields $p\in X\setminus\calC(M)$ and $p\notin\calU(M)$.

Because $X\setminus\calC(M)$ is path connected, $p$ and $q$ belong to the same connected component of $\R^n\setminus\calC(M)$.
Therefore, Lemma~\ref{lem:degree} implies
\[
 \deg_M(q)=\deg_M(p).
\]
This, together with \eqref{eq:degreevalue}, yields
\[
 \sgn(\det M_{\alpha\alpha})=\deg_M(q)=\deg_M(p)=\sgn(\det M_{\varnothing\varnothing})=1.
\]
Thus, $\det M_{\alpha\alpha}>0$.
Since $\alpha\subseteq\nset$ was chosen arbitrarily subject to $\det M_{\alpha\alpha}\neq 0$, every nonzero principal minor of $M$ is positive.
Hence, $M \in P_0$.
\end{proof}

\section{Conclusions}\label{sec:conclusion}
In this paper, we have proved Stone's conjecture, posed in 1981, by showing that every fully semimonotone $Q_0$-matrix is a $P_0$-matrix.
The main ingredient of the proof is a new geometric property of strongly degenerate complementary cones.
Specifically, we have shown that, for any $n\times n$ matrix $M\in E_0^f\cap Q_0$, every strongly degenerate complementary cone of dimension $n-1$ lies on the boundary of $K(M)$.

This property, together with the convexity of $K(M)$, ensures that the interior of $K(M)$ remains path connected after the removal of all strongly degenerate complementary cones.
Using the degree-theoretic properties of the LCP, we have established that every nonzero principal minor of $M$ is positive, thereby settling Stone's conjecture in its full generality.

Since every $P_0$-matrix is fully semimonotone, our main result implies that a $Q_0$-matrix has nonnegative principal minors if and only if it is fully semimonotone.
Equivalently, $E_0^f\cap Q_0=P_0\cap Q_0$.

\bibliographystyle{siamplain}
\bibliography{references}
\end{document}